\documentclass[a4paper,11pt]{amsart}

\usepackage{amsmath,amssymb,amsthm,latexsym,amscd,mathrsfs}
\usepackage{indentfirst}
\usepackage{graphicx}
\usepackage{multirow}
\usepackage{amsfonts}
\usepackage{color}
\usepackage{pictexwd,dcpic}
\usepackage{psfrag}
\usepackage[hidelinks]{hyperref}
\usepackage{comment}
\usepackage{enumerate}

\numberwithin{equation}{section} \theoremstyle{plain}
\newtheorem{thm}{Theorem}[section]

\newtheorem{lem}[thm]{Lemma}

\newtheorem{conj}[thm]{Conjecture}

\newtheorem{rem}[thm]{Remark}

\newtheorem*{AI}{AI Assistance Disclosure}



\title[A Counterexample to the Double Soul Conjecture]{A Counterexample to the Double Soul Conjecture\\ in Dimension Thirty-six}

\author[J. Ge]{Jianquan Ge}
\address{School of Mathematical Sciences, Laboratory of Mathematics and Complex Systems, Beijing Normal University,
Beijing 100875, P. R. China}
\email{jqge@bnu.edu.cn}
\author[Y. Zhou]{Yi Zhou$^{*}$}
\address{School of Mathematical Sciences, Laboratory of Mathematics and Complex Systems, Beijing Normal University,
Beijing 100875, P. R. China}
\email{yizhou@bnu.edu.cn}
\thanks {$^{*}$ the corresponding author.}
\thanks{J. Ge is partially supported by the NSFC (No. 12571049) and the Fundamental Research Funds for the Central Universities.}
\thanks{Y. Zhou is partially supported by the NSFC (No. 12271040) and the Fundamental Research Funds for the Central Universities.}


\begin{document}
\begin{abstract}
We prove that the $36$-dimensional, compact, simply connected homogeneous space
$F_4/((\mathrm{SU}(3)\times\mathrm{SU}(3))/\mathbb{Z}_3)$ admits no double disk bundle decomposition,
and thus provide a counterexample to the double soul conjecture.
\end{abstract}
\maketitle

\section{Introduction}
The soul theorem of Cheeger--Gromoll \cite{CG} states that every complete, connected, noncompact Riemannian manifold
with nonnegative sectional curvature is diffeomorphic to the total space of the normal bundle of
a compact, totally geodesic submanifold (called a soul).
As an analogue for closed manifolds, Grove \cite{Grove} proposed the following Double Soul Conjecture.
\begin{conj}\label{conj:main}
Every closed, simply connected Riemannian manifold with nonnegative sectional curvature admits a double disk bundle decomposition.
\end{conj}
Here a smooth manifold $M$ is said to admit a double disk bundle decomposition
if there exist two smooth disk bundles $DB_\pm\rightarrow B_\pm$ of positive rank over closed smooth manifolds $B_\pm$ and
a diffeomorphism $\varphi: \partial DB_- \rightarrow \partial DB_+$ such that $M$ is diffeomorphic to $DB_-\cup_\varphi DB_+$.
Such decompositions arise naturally from cohomogeneity one actions whose orbit space is a compact interval.

The existence of a double disk bundle decomposition imposes strong constraints on topology.
In dimension $4$, Ge--Tang \cite{GT} and Ge--Radeschi \cite{GR} proved that every closed, simply connected smooth manifold admitting such a decomposition is diffeomorphic to one of $S^4$, $\mathbb{C}P^2$, $S^2\times S^2$ and $\mathbb{C}P^2\#\pm\mathbb{C}P^2$.
In dimension $5$, DeVito--Galaz-Garc\'ia--Kerin \cite{DGGK} showed that the corresponding list consists of $S^5$, the Wu manifold $\mathrm{SU}(3)/\mathrm{SO}(3)$, $S^3\times S^2$ and the total space of the unique nontrivial $S^3$-bundle over $S^2$.
More recently, DeVito--Kerin \cite{DK} proved that every closed, simply connected rational homology sphere of even dimension admitting a double disk bundle decomposition is homeomorphic to a sphere.
Double disk bundle decompositions also play an important role in the construction and classification of isoparametric foliations \cite{Ge, QT}.

For the non-simply connected version of the double soul conjecture, DeVito \cite{DNon} supplied infinitely many
$3$-dimensional counterexamples with positive sectional curvature and flat counterexamples in arbitrarily large dimensions.
In the simply connected case, DeVito--Galaz-Garc\'ia--Kerin \cite{DGGK} verified Conjecture \ref{conj:main} for all then-known examples of positive sectional curvature.
Among classical examples of nonnegative sectional curvature,
Conjecture \ref{conj:main} holds for compact, simply connected homogeneous spaces of dimension at most $10$
and simply connected biquotients of dimension at most $7$ \cite{GG}.
Nevertheless, the following homogeneous space provides a counterexample, even though
the compact, simply connected exceptional Lie group $F_4$ admits a cohomogeneity one action \cite[Theorem 18]{Kollross}.

\begin{thm}\label{thm:main}
The compact, simply connected homogeneous space
$$F_4\big/\big((\operatorname{SU}(3)\times\operatorname{SU}(3))/\mathbb{Z}_3\big)$$
admits no double disk bundle decomposition.
\end{thm}

The isotropy group $K:=(\operatorname{SU}(3)\times\operatorname{SU}(3))/\mathbb{Z}_3$ was described explicitly in \cite[Subsection 2.3]{Yokota}.
The quotient manifold $X:=F_4/K$ is a compact homogeneous space of dimension $52-2\cdot8=36$.
Since $F_4$ is simply connected and $K$ is connected, the long exact sequence of homotopy groups for the fiber bundle
$K\rightarrow F_4\rightarrow X$ implies that $X$ is simply connected.
The standard homogeneous metric (induced by the Killing form of the compact Lie algebra $\mathfrak{f}_4$) on $X$
is an Einstein metric \cite[Lemma 4.6 and p. 608]{WZ} with nonnegative sectional curvature \cite[Theorem 4.14.6]{BN}.
Therefore, Theorem \ref{thm:main} provides a counterexample to the double soul conjecture.

To prove Theorem \ref{thm:main}, we assume for the sake of contradiction that $X$ admits a double disk bundle decomposition.
The rest of this paper is organized as follows.
In Section \ref{Prelim}, we use the rational homotopy groups of $X$ and Grove--Halperin's classification to derive restrictions on the two disk bundles, leaving only three cases to consider (Lemma \ref{lem:ranks}).
In Section \ref{mainpf}, we first lift the two disk bundles to $F_4$, since its cohomology ring is well understood in the literature.
Then we show that the Gysin homomorphisms associated with the two lifted base spaces have the same image
and derive dimension formulas for this common image (Lemma \ref{lem:residues}).
Finally, we use these dimension formulas, together with Steenrod reduced powers and the long exact sequence \eqref{seq:key},
to exclude all three cases separately.

\section{Preliminaries}\label{Prelim}

Suppose that $X$ splits as a union of the total spaces of two disk bundles
$$D^{l_\pm+1}\rightarrow DB_\pm\xrightarrow{\pi_\pm} B_\pm,$$
glued along the common boundary $L=\partial DB_\pm$.
By \cite[Propositions 4.1 and 4.2]{DGGK}, we may assume without loss of generality that $B_\pm$ are connected and $l_+\geq l_-\geq1$.

In preparation for the proof of Lemma \ref{lem:ranks}, we first compute the rational homotopy groups
and the Euler characteristic of $X$.
The notation $\pi_1(M)\otimes\mathbb{Q}$ will be used only when $\pi_1(M)$ is abelian.
\begin{lem}\label{lem:homotopy}
For any integer $q\geq1$,
$$\pi_q(X)\otimes\mathbb{Q}\cong\begin{cases}
\,\mathbb{Q}   &\mbox{if}\ q=4,11,15,23,\\
\,\mathbb{Q}^2 &\mbox{if}\ q=6,\\
\,0            &\mbox{otherwise}.
\end{cases}$$
\end{lem}
\begin{proof}
The rational homotopy types of $\operatorname{SU}(3)$ and $F_4$ \cite[Table II]{KZ} imply that for any integer $q\geq1$,
$$\pi_q(\operatorname{SU}(3))\otimes\mathbb{Q}\cong\begin{cases}
\,\mathbb{Q} &\mbox{if}\ q=3,5,\\
\,0          &\mbox{otherwise},
\end{cases}$$ and
$$\pi_q(F_4)\otimes\mathbb{Q}\cong\begin{cases}
\,\mathbb{Q} &\mbox{if}\ q=3,11,15,23,\\
\,0          &\mbox{otherwise}.
\end{cases}$$
Note that $\pi_1(K)\cong\mathbb{Z}_3$, so $\pi_1(K)\otimes\mathbb{Q}=0$.
For each integer $q\geq2$,
$$\pi_q(K)\cong\pi_q(\operatorname{SU}(3)\times\operatorname{SU}(3))\cong\pi_q(\operatorname{SU}(3))\oplus\pi_q(\operatorname{SU}(3)),$$
and thus $$\pi_q(K)\otimes\mathbb{Q}\cong(\pi_q(\operatorname{SU}(3))\otimes\mathbb{Q})\oplus(\pi_q(\operatorname{SU}(3))\otimes\mathbb{Q})
\cong\begin{cases}
\,\mathbb{Q}^2 &\mbox{if}\ q=3,5,\\
\,0          &\mbox{otherwise}.
\end{cases}$$
Since $F_4$ is a compact, connected, simple Lie group and $K$ is a nonabelian, connected, closed subgroup,
it follows from \cite[Corollary 15]{Terzic} that $\pi_3(X)\otimes\mathbb{Q}=0$.
For each even integer $q\geq2$, the long exact sequence of homotopy groups for the fiber bundle
$K\rightarrow F_4\rightarrow X$ yields the exact sequences
$$0\rightarrow \pi_{q}(X)\otimes\mathbb{Q}
\rightarrow \pi_{q-1}(K)\otimes\mathbb{Q}
\rightarrow \pi_{q-1}(F_4)\otimes\mathbb{Q}
\rightarrow \pi_{q-1}(X)\otimes\mathbb{Q},$$
$$\pi_{q+1}(K)\otimes\mathbb{Q}
\rightarrow \pi_{q+1}(F_4)\otimes\mathbb{Q}
\rightarrow \pi_{q+1}(X)\otimes\mathbb{Q}
\rightarrow 0.$$
A straightforward computation using these exact sequences completes the proof.
\end{proof}

\begin{lem}\label{lem:Euler}
The Euler characteristic of $X$ is $\chi(X)=32$.
\end{lem}
\begin{proof}
It follows from Lemma \ref{lem:homotopy} that $X$ is rationally elliptic and
$\pi_*(X)\otimes\mathbb{Q}$ has a basis consisting of elements of degrees $4, 6, 6, 11, 15, 23$.
Then by \cite[Proposition 32.16]{FHT}, we have
\[\chi(X)=\frac{\frac{11+1}{2}\cdot\frac{15+1}{2}\cdot\frac{23+1}{2}}{\frac{4}{2}\cdot\frac{6}{2}\cdot\frac{6}{2}}
=\frac{6\cdot8\cdot12}{2\cdot3\cdot3}=32.\qedhere\]
\end{proof}

Now we establish some restrictions on the disk bundles $D^{l_\pm+1}\rightarrow DB_\pm\to B_\pm$.
\begin{lem}\label{lem:ranks}
Both disk bundles $D^{l_\pm+1}\rightarrow DB_\pm\to B_\pm$ are orientable, and
there exists $m\in\{5,7,11\}$ such that $l_-+l_+\in\{m,2m,4m\}$.
\end{lem}
\begin{proof}
For the homotopy fiber $F$ of the inclusion map $L\rightarrow X$,
we use Grove--Halperin's classification \cite[Theorem 1.8]{GH} in the form given by \cite[Theorem 4.4]{DGGK}.
Let $\Omega S^n$ be the loop space factor in the rational homotopy type of $F$.
By \cite[Theorem 4.11]{DGGK}, there exists a nontrivial homomorphism
$\pi_{s+1}(X)\otimes\mathbb{Q}\rightarrow\pi_s(F)\otimes\mathbb{Q}$, where $s=n-1$ if $n$ is odd and $s=2n-2$ if $n$ is even.
Thus we have $\pi_n(X)\otimes\mathbb{Q}\neq0$ if $n$ is odd and $\pi_{2n-1}(X)\otimes\mathbb{Q}\neq0$ if $n$ is even.
It follows from Lemma \ref{lem:homotopy} that
\begin{equation}\label{eq:spheres}
n\in\{6,8,11,12,15,23\}.
\end{equation}

Now we consider the sphere bundles $S^{l_\pm}\rightarrow L\rightarrow B_\pm$ associated to
the disk bundles $D^{l_\pm+1}\rightarrow DB_\pm\rightarrow B_\pm$.
By \cite[Theorem 4.4]{DGGK}, if at least one of these sphere bundles is nonorientable,
then either $n=7$ or $n\equiv 1\pmod 4$, which contradicts \eqref{eq:spheres}.
Therefore, both sphere bundles, and hence both disk bundles, are orientable.


Since both sphere bundles $S^{l_\pm}\rightarrow L\rightarrow B_\pm$ are orientable,
it follows from \cite[Theorem 4.4]{DGGK} and \eqref{eq:spheres} that either $l_-+l_+=n-1$ or $l_-=l_+=n-1$,
and thus $l_-+l_+\in\{5,7,10,11,14,20,22,28,44\}$.
Consequently, we have $l_-+l_+\in\{m,2m,4m\}$ for an integer $m\in\{5,7,11\}$.
\end{proof}

\section{Proof of Theorem \ref{thm:main}}\label{mainpf}
In view of Lemma \ref{lem:ranks}, it remains to rule out the three possibilities $m=5,7,11$.
We follow the strategy outlined at the end of the introduction.

\subsection{The lift to $F_4$}\label{lift}
Choose continuous sections $B_\pm\rightarrow DB_\pm\setminus L$ \cite[Theorem 12.2]{Steenrod} 
and identify each $B_\pm$ with its image. 
Since the fibers are contractible, it follows from the long exact sequence of homotopy groups for the fiber bundle
$D^{l_\pm+1}\rightarrow DB_\pm\xrightarrow{\pi_\pm} B_\pm$ and the Whitehead theorem that
the projection maps $\pi_\pm: DB_\pm\rightarrow B_\pm$ are homotopy equivalences.

Let $f: F_4\rightarrow X$ be the quotient map,
and let $\widetilde{B}_\pm=f^{-1}(B_\pm)$, $\widetilde{DB}_\pm=f^{-1}(DB_\pm)$, $\widetilde{L}=f^{-1}(L)$.
Let $$i_\pm: B_\pm\xrightarrow{j_\pm} DB_\pm\xrightarrow{k_\pm} X,\quad
\tilde{i}_\pm: \widetilde{B}_\pm\xrightarrow{\tilde{j}_\pm} \widetilde{DB}_\pm\xrightarrow{\tilde{k}_\pm} F_4$$
be the inclusion maps.
Since $\pi_\pm\circ j_\pm=\operatorname{Id}_{B_\pm}$ implies that $j_\pm\circ\pi_\pm\simeq\operatorname{Id}_{DB_\pm}$,
we have $$k_\pm\simeq k_\pm\circ j_\pm\circ\pi_\pm=i_\pm\circ\pi_\pm.$$
It follows from \cite[Theorem 11.5]{Steenrod} that the induced bundles of the principal $K$-bundle
$\xi=(F_4, f, X)$ under $k_\pm$ and $i_\pm\circ\pi_\pm$ are isomorphic.
Then by the bundle isomorphisms $$\xi|_{DB_\pm}\cong k_\pm^*\xi\cong (i_\pm\circ\pi_\pm)^*\xi\cong \pi_\pm^*(i_\pm^*\xi)\cong\pi_\pm^*(\xi|_{B_\pm}),$$
we can choose projection maps $\tilde{\pi}_\pm: \widetilde{DB}_\pm\rightarrow\widetilde{B}_\pm$
such that the following diagram commutes.
$${\setlength{\arraycolsep}{2pt}\begin{array}{ccc}
\widetilde{DB}_\pm &\xrightarrow{\ \tilde{\pi}_\pm\ } &\widetilde{B}_\pm\\
{\scriptstyle f}\bigg\downarrow\quad & &{\scriptstyle f}\bigg\downarrow\quad \\
DB_\pm &\xrightarrow{\ \pi_\pm\ } &B_\pm
\end{array}}$$
Since $\tilde{\pi}_\pm|_{\widetilde B_\pm}$ is a homeomorphism,
we may assume that $\tilde{\pi}_\pm|_{\widetilde{B}_\pm}=\operatorname{Id}_{\widetilde{B}_\pm}$.

It follows that the disk bundles $D^{l_\pm+1}\rightarrow\widetilde{DB}_\pm\xrightarrow{\tilde{\pi}_\pm} \widetilde{B}_\pm$
are isomorphic to the induced bundles of $D^{l_\pm+1}\rightarrow DB_\pm\xrightarrow{\pi_\pm} B_\pm$ under $f|_{\widetilde{B}_\pm}$.
Choose orientations for these disk bundles such that $f$ is orientation-preserving on each fiber.
By the same argument, the projections $\tilde{\pi}_\pm$ are homotopy equivalences, with $\tilde{j}_\pm$ as homotopy inverses.

\subsection{The images of the Gysin homomorphisms}\label{Gysinhomo}
Let $p$ be an odd prime. We use cohomology with coefficients in $\mathbb{Z}_p$, and
adopt the convention that cohomology groups of negative degrees are zero.
For each $q\in\mathbb{Z}$, we have the commutative diagram
$${\setlength{\arraycolsep}{1pt}\begin{array}{ccccccc}
H^{q-l_\pm-1}(B_\pm;\mathbb{Z}_p) &\xrightarrow{\ \ \Phi\ \ } & H^q(DB_\pm, L;\mathbb{Z}_p)
&\xleftarrow{\ \ \kappa_\pm^*\ \ } &H^q(X,DB_\mp;\mathbb{Z}_p)
&\xrightarrow{\ \ \iota_\mp^*\ \ } & H^q(X;\mathbb{Z}_p)\\
{\scriptstyle f^*}\bigg\downarrow\quad
& &{\scriptstyle f^*}\bigg\downarrow\quad & & {\scriptstyle f^*}\bigg\downarrow\quad
& &{\scriptstyle f^*}\bigg\downarrow\quad\\
H^{q-l_\pm-1}(\widetilde{B}_\pm;\mathbb{Z}_p) &\xrightarrow{\ \ \widetilde{\Phi}\ \ }
&H^q(\widetilde{DB}_\pm, \widetilde{L};\mathbb{Z}_p) &\xleftarrow{\ \ \tilde{\kappa}_\pm^*\ \ }
&H^q(F_4,\widetilde{DB}_\mp;\mathbb{Z}_p) &\xrightarrow{\ \ \tilde{\iota}_\mp^*\ \ }
&H^q(F_4;\mathbb{Z}_p),
\end{array}}$$
where $\Phi, \widetilde{\Phi}$ are the Thom isomorphisms (see \cite[pp. 441--442]{Hatcher}, \cite[p. 259]{Spanier}), and
$$\kappa_\pm: (DB_\pm, L)\rightarrow (X, DB_\mp),\quad
\tilde{\kappa}_\pm: (\widetilde{DB}_\pm, \widetilde{L})\rightarrow (F_4, \widetilde{DB}_\mp),$$
$$\iota_\mp: (X,\varnothing)\rightarrow (X, DB_\mp),\quad
\tilde{\iota}_\mp: (F_4,\varnothing)\rightarrow (F_4, \widetilde{DB}_\mp)$$ are inclusion maps.
By the excision theorem (together with collar neighborhoods and homotopy invariance),
we conclude that $\kappa_\pm^*, \tilde{\kappa}_\pm^*$ are isomorphisms.
\pagebreak[1]
Define the Gysin homomorphisms by
$$i_\pm^!=\iota_\mp^*\circ(\kappa_\pm^*)^{-1}\circ\Phi:H^q(B_\pm;\mathbb{Z}_p)\rightarrow H^{q+l_\pm+1}(X;\mathbb{Z}_p),$$
$$\tilde{i}_\pm^!=\tilde{\iota}_\mp^*\circ(\tilde{\kappa}_\pm^*)^{-1}\circ\widetilde{\Phi}:
H^q(\widetilde{B}_\pm;\mathbb{Z}_p)\rightarrow H^{q+l_\pm+1}(F_4;\mathbb{Z}_p).$$

We first show that the Gysin homomorphisms $\tilde{i}_-^!$ and $\tilde{i}_+^!$ have the same image.
The long exact sequence of the pair $(F_4,\widetilde{DB}_\mp)$ yields
\begin{equation}\label{seq:pair}
\cdots\xrightarrow{\delta} H^q(F_4,\widetilde{DB}_\mp;\mathbb{Z}_p)\xrightarrow{\tilde{\iota}_\mp^*} H^q(F_4;\mathbb{Z}_p)
\xrightarrow{\tilde{k}_\mp^*} H^q(\widetilde{DB}_\mp;\mathbb{Z}_p)\xrightarrow{\delta}\cdots.
\end{equation}
Since the inclusion maps $\tilde{j}_\mp: \widetilde{B}_\mp\rightarrow \widetilde{DB}_\mp$ are homotopy equivalences,
we have isomorphisms $$\tilde{j}_\mp^*: H^*(\widetilde{DB}_\mp;\mathbb{Z}_p)\rightarrow H^*(\widetilde{B}_\mp;\mathbb{Z}_p).$$
Then by $\tilde{i}_\pm^!=\tilde{\iota}_\mp^*\circ(\tilde{\kappa}_\pm^*)^{-1}\circ\widetilde{\Phi}$ and
$\tilde{i}_\mp^*=\tilde{j}_\mp^*\circ\tilde{k}_\mp^*$, the long exact sequence \eqref{seq:pair} becomes
\begin{equation}\label{seq:key}
\cdots\xrightarrow{\delta'} H^{q-l_\pm-1}(\widetilde{B}_\pm;\mathbb{Z}_p)\xrightarrow{\tilde{i}_\pm^!} H^q(F_4;\mathbb{Z}_p)
\xrightarrow{\tilde{i}_\mp^*} H^q(\widetilde{B}_\mp;\mathbb{Z}_p)\xrightarrow{\delta'}\cdots,
\end{equation}
and hence
$$\operatorname{im}\tilde{i}_\pm^!=\operatorname{ker}\tilde{i}_\mp^*.$$
It follows from \cite[Theorem 12]{Gottlieb} and $p\nmid\chi(X)=2^5$ that for each integer $q\geq1$, the homomorphism
$$f^*:H^q(X;\mathbb{Z}_p)\rightarrow H^q(F_4;\mathbb{Z}_p)$$ is trivial.
Hence we have
\begin{equation}\label{eq:units}
\tilde{i}_\pm^!(1_{\widetilde{B}_\pm})=\tilde{i}_\pm^!(f^*1_{B_\pm})=f^*i_\pm^!(1_{B_\pm})=0,
\end{equation}
where $1_{B_\pm}$ and $1_{\widetilde{B}_\pm}$ are the units of the cohomology rings
$H^*(B_\pm;\mathbb{Z}_p)$ and $H^*(\widetilde{B}_\pm;\mathbb{Z}_p)$, respectively.
Note that we have the commutative diagram 
$${\setlength{\arraycolsep}{0pt}\begin{array}{ccc}
\widetilde{B}_\pm &\xrightarrow{\ \ \tilde{\lambda}_\pm\ \ } &(\widetilde{DB}_\pm,\widetilde{L})\\
{\scriptstyle \tilde{i}_\pm}\bigg\downarrow\quad & &{\scriptstyle \tilde{\kappa}_\pm}\bigg\downarrow\quad\\
F_4 &\xrightarrow{\ \ \tilde{\iota}_\mp\ \ } &\ (F_4, \widetilde{DB}_\mp),
\end{array}}$$
where $\tilde{\lambda}_\pm: \widetilde{B}_\pm=(\widetilde{B}_\pm,\varnothing)\rightarrow(\widetilde{DB}_\pm,\widetilde{L})$
are inclusion maps.
It follows that 
$$\tilde{i}_\pm^*\circ\tilde{i}_\pm^!=\tilde{i}_\pm^*\circ\tilde{\iota}_\mp^*\circ(\tilde{\kappa}_\pm^*)^{-1}\circ\widetilde{\Phi}
=\tilde{\lambda}_\pm^*\circ\widetilde{\Phi}.$$
Then by \cite[p. 251]{Spanier} and \eqref{eq:units}, we obtain that for any $\alpha\in H^*(\widetilde{B}_\pm;\mathbb{Z}_p)$,
$$\tilde{i}_\pm^*(\,\tilde{i}_\pm^!(\alpha))=\tilde{\lambda}_\pm^*(\widetilde{\Phi}(\alpha))
=\tilde{\lambda}_\pm^*(\tilde{\pi}_\pm^*\alpha\smile\widetilde{\Phi}(1_{\widetilde{B}_\pm}))
=\tilde{j}_\pm^*(\tilde{\pi}_\pm^*\alpha)\smile\tilde{i}_\pm^*(\,\tilde{i}_\pm^!(1_{\widetilde{B}_\pm}))=0.$$
It follows that $\operatorname{im}\tilde{i}_\pm^!\subseteq\operatorname{ker}\tilde{i}_\pm^*=\operatorname{im}\tilde{i}_\mp^!$, and thus
$$\operatorname{im}\tilde{i}_-^!=\operatorname{im}\tilde{i}_+^!.$$

Denote this common image $\operatorname{im}\tilde{i}_\pm^!$ by $I=\bigoplus_{q\in\mathbb{Z}}\,I^q$,
where $I^q\subseteq H^q(F_4;\mathbb{Z}_p)$.
For each residue class $[a]_m\in\mathbb{Z}_m$, let
$$\mathcal{I}_{[a]_m}:=\sum_{q\in[a]_m}\dim I^q,\quad
\mathcal{H}_{[a]_m}:=\sum_{q\in[a]_m}\dim H^q(F_4;\mathbb{Z}_p).$$
Then $0\leq\mathcal{I}_{[a]_m}\leq\mathcal{H}_{[a]_m}$, and either case of equality may help us to derive a contradiction.
To this end, we establish the following dimension formulas.

\begin{lem}\label{lem:residues}
For each $[a]_m\in\mathbb{Z}_m$, we have
\begin{equation}\label{eq:dimsum}
\mathcal{I}_{[a]_m}+\mathcal{I}_{[a+1]_m}=\mathcal{H}_{[a]_m},
\end{equation}
\begin{equation}\label{eq:dimI}
\mathcal{I}_{[a]_m}=\frac{1}{2}\sum_{b=0}^{m-1}(-1)^b\,\mathcal{H}_{[a+b]_m}.
\end{equation}
\end{lem}
\begin{proof}
For each $q\in\mathbb{Z}$, the long exact sequence \eqref{seq:key} yields the exact sequence
\begin{equation}\label{eq:thom}
H^q(F_4;\mathbb{Z}_p)
\xrightarrow{\tilde{i}_\mp^*} H^q(\widetilde{B}_\mp;\mathbb{Z}_p)
\xrightarrow{\delta'} H^{q-l_\pm}(\widetilde{B}_\pm;\mathbb{Z}_p)
\xrightarrow{\tilde{i}_\pm^!} H^{q+1}(F_4;\mathbb{Z}_p).
\end{equation}
Then by exactness and the rank--nullity theorem, we have
\begin{equation}\label{eq:dim}
\dim H^q(F_4;\mathbb{Z}_p)-\dim I^q-\dim I^{q+1}
=\dim H^q(\widetilde{B}_\mp;\mathbb{Z}_p)-\dim H^{q-l_\pm}(\widetilde{B}_\pm;\mathbb{Z}_p).
\end{equation}
Set $\Delta_{[a]_m}=\mathcal{H}_{[a]_m}-\mathcal{I}_{[a]_m}-\mathcal{I}_{[a+1]_m}$.
Taking the upper sign in \eqref{eq:dim} and summing over $q\in[a]_m$, we have
$$\Delta_{[a]_m}=\sum_{q\in[a]_m}\dim H^q(\widetilde{B}_-;\mathbb{Z}_p)\quad
-\sum_{q\in[a-l_+]_m}\dim H^q(\widetilde{B}_+;\mathbb{Z}_p).$$
Taking the lower sign in \eqref{eq:dim} and summing over $q\in[a-l_+]_m$, we have
$$\Delta_{[a-l_+]_m}=\sum_{q\in[a-l_+]_m}\dim H^q(\widetilde{B}_+;\mathbb{Z}_p)\quad
-\sum_{q\in[a-l_+-l_-]_m}\dim H^q(\widetilde{B}_-;\mathbb{Z}_p).$$
Since Lemma \ref{lem:ranks} implies that $m\mid l_-+l_+$,
we obtain that $\Delta_{[a]_m}=-\Delta_{[a-l_+]_m}$ for each $[a]_m\in\mathbb{Z}_m$.
It follows that $$\Delta_{[a]_m}=(-1)^m\Delta_{[a-ml_+]_m}=-\Delta_{[a]_m},$$
and thus $\Delta_{[a]_m}=0$, which proves \eqref{eq:dimsum}.
Combining \eqref{eq:dimsum} with the fact that
$$\mathcal{I}_{[a]_m}=\frac{1}{2}\left(\mathcal{I}_{[a]_m}+\mathcal{I}_{[a+m]_m}\right)
=\frac{1}{2}\sum_{b=0}^{m-1}(-1)^b\left(\mathcal{I}_{[a+b]_m}+\mathcal{I}_{[a+b+1]_m}\right),$$
we obtain \eqref{eq:dimI}.
\end{proof}

\subsection{Contradictions in the three cases}\label{Contradictions}

Let $p=7$ for $m=5$ and $p=5$ for $m=7$. According to \cite[p. 1353]{Kumpel},
the cohomology ring of $F_4$ with coefficients in $\mathbb{Z}_p$ can be described by
$$H^*(F_4;\mathbb{Z}_p)\cong
\Lambda_{\mathbb{Z}_p}(x_3,x_{11},x_{15},x_{23})$$
with the generators $x_q\in H^q(F_4;\mathbb{Z}_p)$ satisfying
\begin{align}
\mathscr{P}^1x_3=x_{15},\quad \mathscr{P}^1x_{11}=x_{23} &\quad \mbox{if}\ p=7, \label{eq:P17}\\
\mathscr{P}^1x_{15}=x_{23} &\quad \mbox{if}\ p=5, \label{eq:P15}
\end{align}
where $\Lambda_{\mathbb{Z}_p}$ denotes the exterior algebra over $\mathbb{Z}_p$,
and $$\mathscr{P}^r:H^q(F_4;\mathbb{Z}_p)\rightarrow H^{q+2r(p-1)}(F_4;\mathbb{Z}_p)$$
denotes the Steenrod reduced power.
Since $I=\operatorname{im}\tilde{i}_\pm^!=\operatorname{ker}\tilde{i}_\mp^*$,
the naturality of Steenrod reduced powers implies that for each integer $r\geq0$,
\begin{equation}\label{eq:P1inv}
\mathscr{P}^r(I)\subseteq I.
\end{equation}
In Table \ref{H^*basis}, we list a basis for each nonzero cohomology group $H^q(F_4;\mathbb{Z}_p)$.
\begin{table}[ht!]
\caption{A basis of $H^q(F_4;\mathbb{Z}_p)$ for $p=5,7$}\label{H^*basis}
\centering
\begin{tabular}{cc||cc||cc}
\hline
$q$ &\makebox[6em]{Basis} &\ $q$ &\makebox[6em]{Basis} &\ $q$ &\makebox[6em]{Basis}\\
\hline
$0$  &$1$         &\ $18$ &$x_3x_{15}$                &\ $37$ &$x_3x_{11}x_{23}$\\
$3$  &$x_3$       &\ $23$ &$x_{23}$                   &\ $38$ &$x_{15}x_{23}$\\
$11$ &$x_{11}$    &\ $26$ &$x_3x_{23},\,x_{11}x_{15}$ &\ $41$ &$x_3x_{15}x_{23}$\\
$14$ &$x_3x_{11}$ &\ $29$ &$x_3x_{11}x_{15}$          &\ $49$ &$x_{11}x_{15}x_{23}$\\
$15$ &$x_{15}$    &\ $34$ &$x_{11}x_{23}$             &\ $52$ &$x_3x_{11}x_{15}x_{23}$\\
\hline
\end{tabular}
\end{table}

Case (1): $m=5$. We consider the cohomology ring of $F_4$ with coefficients in $\mathbb{Z}_7$.
Then the following values are obtained from Table \ref{H^*basis} and Lemma \ref{lem:residues}.
$$\begin{array}{cccccc}
\hline
a\quad&0&1&2&3&4\\
\hline
\mathcal{H}_{[a]_5}\quad&2&4&2&4&4\\
\mathcal{I}_{[a]_5}\quad&0&2&2&0&4\\
\hline
\end{array}$$
Since $\mathcal{I}_{[4]_5}=\mathcal{H}_{[4]_5}=4$, we obtain that $I^q=H^q(F_4;\mathbb{Z}_7)\neq0$ for $q\in\{14,29,34,49\}$.
In particular, $x_3x_{11}\in I^{14}$.
Note that $H^{27}(F_4;\mathbb{Z}_7)=H^{35}(F_4;\mathbb{Z}_7)=0$, so $\mathscr{P}^2x_3=\mathscr{P}^2x_{11}=0$.
Then by the Cartan formula and \eqref{eq:P17},
$$\mathscr{P}^2(x_3x_{11})=\mathscr{P}^1(x_3)\mathscr{P}^1(x_{11})=x_{15}x_{23}.$$
It follows from \eqref{eq:P1inv} that $x_{15}x_{23}\in I^{38}$, and thus we have $I^{38}\neq0$.
Since $38\equiv3\pmod5$ and $\mathcal{I}_{[3]_5}=0$, we also have $I^{38}=0$, which is a contradiction.

Case (2): $m=7$. We consider the cohomology ring of $F_4$ with coefficients in $\mathbb{Z}_5$.
Similarly, the following values are obtained from Table \ref{H^*basis} and Lemma \ref{lem:residues}.
$$\begin{array}{cccccccc}
\hline
a\quad&0&1&2&3&4&5&6\\
\hline
\mathcal{H}_{[a]_7}\quad&3&2&2&3&2&2&2\\
\mathcal{I}_{[a]_7}\quad&1&2&0&2&1&1&1\\
\hline
\end{array}$$
Since $\mathcal{I}_{[1]_7}=\mathcal{H}_{[1]_7}=2$, we obtain that $I^q=H^q(F_4;\mathbb{Z}_5)\neq0$ for $q\in\{15,29\}$.
In particular, $x_{15}\in I^{15}$.
It follows from \eqref{eq:P15} and \eqref{eq:P1inv} that $x_{23}\in I^{23}$, and thus we have $I^{23}\neq0$.
Since $23\equiv2\pmod7$ and $\mathcal{I}_{[2]_7}=0$, we also have $I^{23}=0$, which is a contradiction.

Case (3): $m=11$. We consider the cohomology ring of $F_4$ with coefficients in $\mathbb{Z}_3$.
According to \cite[Theorem 1.1]{DZ},
$$H^*(F_4;\mathbb{Z}_3)\cong\mathbb{Z}_3[x_8]/\langle x_8^3\rangle\otimes\Lambda_{\mathbb{Z}_3}(x_3,x_7,x_{11},x_{15}),$$
where $x_q\in H^q(F_4;\mathbb{Z}_3)$.
By the Poincar\'{e} polynomial
$$\sum_{q=0}^{52}\dim H^q(F_4;\mathbb{Z}_3)\,t^q
=(1+t^8+t^{16})(1+t^3)(1+t^7)(1+t^{11})(1+t^{15}),$$
we compute the dimensions of the nonzero cohomology groups $H^q(F_4;\mathbb{Z}_3)$, which are listed in Table \ref{H^*basis3}.

\begin{table}[ht!]
\caption{Dimensions of the nonzero cohomology groups $H^q(F_4;\mathbb{Z}_3)$}
\label{H^*basis3}
\centering
\begin{tabular}{cc}
\hline
$\dim H^q(F_4;\mathbb{Z}_3)\qquad$ & \multicolumn{1}{c}{$\quad q$}\\
\hline
$1\qquad$ &$0,3,7,8,10,14,16,21,25,27,31,36,38,42,44,45,49,52$\\
$2\qquad$ &$11,15,19,22,23,29,30,33,37,41$\\
$3\qquad$ &$18,34$\\
$4\qquad$ &$26$\\
\hline
\end{tabular}
\end{table}

The following values are obtained from Table \ref{H^*basis3} and Lemma \ref{lem:residues}.
$$\begin{array}{cccccccccccc}
\hline
a\quad&0&1&2&3&4&5&6&7&8&9&10\\
\hline
\mathcal{H}_{[a]_{11}}\quad&8&6&0&4&8&4&0&6&8&2&2\\
\mathcal{I}_{[a]_{11}}\quad&2&6&0&0&4&4&0&0&6&2&0\\
\hline
\end{array}$$
Since $\mathcal{I}_{[5]_{11}}=\mathcal{H}_{[5]_{11}}=4$,  we obtain that $I^q=H^q(F_4;\mathbb{Z}_3)\neq0$ for $q\in\{16,27,38,49\}$.

Finally, we show that $I^{16}=0$, contradicting the preceding conclusion.
Taking the lower sign in \eqref{eq:thom} with $q=15-l_+$, we have the exact sequence
$$H^{15-l_+}(F_4;\mathbb{Z}_3)
\xrightarrow{\tilde{i}_+^*} H^{15-l_+}(\widetilde{B}_+;\mathbb{Z}_3)
\xrightarrow{\delta'} H^{15-l_+-l_-}(\widetilde{B}_-;\mathbb{Z}_3).$$
By Lemma \ref{lem:ranks}, we have $l_-+l_+\in\{11,22,44\}$, so $15-l_+-l_-\in\{4,-7,-29\}$ and $l_+\geq6$.
Taking the upper sign in \eqref{eq:thom} with $q=4$, we have the exact sequence
$$H^4(F_4;\mathbb{Z}_3)
\xrightarrow{\tilde{i}_-^*} H^4(\widetilde{B}_-;\mathbb{Z}_3)
\xrightarrow{\delta'} H^{4-l_+}(\widetilde{B}_+;\mathbb{Z}_3).$$
Since $H^4(F_4;\mathbb{Z}_3)=0$ and $4-l_+<0$, we obtain that $H^4(\widetilde{B}_-;\mathbb{Z}_3)=0$.
It follows that $H^{15-l_+-l_-}(\widetilde{B}_-;\mathbb{Z}_3)=0$,
and thus $\tilde{i}_+^*: H^{15-l_+}(F_4;\mathbb{Z}_3)\rightarrow H^{15-l_+}(\widetilde{B}_+;\mathbb{Z}_3)$ is surjective.
Then for any $\alpha\in H^{15-l_+}(\widetilde{B}_+;\mathbb{Z}_3)$, there exists
$\beta\in H^{15-l_+}(F_4;\mathbb{Z}_3)$ such that $\alpha=\tilde{i}_+^*\beta$.
Recall that $\tilde{i}_+^!=\tilde{\iota}_-^*\circ(\tilde{\kappa}_+^*)^{-1}\circ\widetilde{\Phi}$.
Since $\tilde{\kappa}_+^*: H^{l_++1}(F_4,\widetilde{DB}_-;\mathbb{Z}_3)\rightarrow
H^{l_++1}(\widetilde{DB}_+, \widetilde{L};\mathbb{Z}_3)$ is an isomorphism,
there exists $\gamma\in H^{l_++1}(F_4,\widetilde{DB}_-;\mathbb{Z}_3)$ such that $\tilde{\kappa}_+^*\gamma=\widetilde{\Phi}(1_{\widetilde{B}_+})$.
It follows from \eqref{eq:units} that $\tilde{\iota}_-^*\gamma=\tilde{i}_+^!(1_{\widetilde{B}_+})=0$.
Note that $\tilde{\pi}_+^*\circ\tilde{i}_+^*=\tilde{\pi}_+^*\circ\tilde{j}_+^*\circ\tilde{k}_+^*=\tilde{k}_+^*$.
Then by \cite[p. 251]{Spanier}, we have
$$\widetilde{\Phi}(\alpha)=\tilde{\pi}_+^*\alpha\smile\widetilde{\Phi}(1_{\widetilde{B}_+})
=\tilde{k}_+^*\beta\smile\tilde{\kappa}_+^*\gamma=\tilde{\kappa}_+^*(\beta\smile\gamma),$$
and thus
$$\tilde{i}_+^!(\alpha)=\tilde{\iota}_-^*(\beta\smile\gamma)=\beta\smile\tilde{\iota}_-^*\gamma=0\in H^{16}(F_4;\mathbb{Z}_3).$$
It follows that $I^{16}=0$, which completes the proof.
\qed

\begin{rem}
In the proof of Theorem \ref{thm:main}, smoothness is used only to apply certain results from \cite{DGGK},
which can also be proved by purely topological arguments. One can therefore deduce that
the homogeneous space $F_4\big/\big((\operatorname{SU}(3)\times\operatorname{SU}(3))/\mathbb{Z}_3\big)$
is not homeomorphic to a union of the total spaces of two topological disk bundles of positive rank over closed topological manifolds,
glued along their boundaries by a homeomorphism.
\end{rem}

\begin{AI}
This counterexample was found by AI while the authors were testing a proof strategy for the double soul conjecture.
After further discussions, the authors fully understood and refined the original argument.
The authors wrote all the mathematical content and take full responsibility for this manuscript.
In fact, AI has claimed further counterexamples, including all compact, simply connected, irreducible Riemannian symmetric spaces that are not currently known to admit a cohomogeneity one action, together with intricate proofs that the authors have not yet verified.
\end{AI}

\end{document}